\documentclass[11pt,a4paper]{article}
\usepackage[margin=25mm]{geometry}
\usepackage{parskip}
\usepackage[T1]{fontenc}
\usepackage{mathpazo}
\RequirePackage[english]{babel}
\usepackage{amsmath,amssymb,amsthm}
\usepackage{tikz}
\usetikzlibrary{arrows.meta}
\usepackage{placeins}
\newtheorem{theorem}{Theorem}
\newtheorem{lemma}[theorem]{Lemma}
\newtheorem{claim}{Claim}
\newenvironment{claimproof} {\begin{proof}}{\end{proof}}

\makeatletter
\renewenvironment{proof}[1][\proofname]
{\par\pushQED{\qed}
  \normalfont\topsep6\p@\@plus6\p@\relax\trivlist
  \item[\hskip\labelsep\bfseries#1\@addpunct{.}]
  \ignorespaces}
{\popQED\endtrivlist\@endpefalse}
\makeatother

\DeclareMathOperator{\diam}{diam}
\DeclareMathOperator{\dist}{dist}

\newcommand{\C}{\mathcal R}
\newcommand{\ceil}[1]{\left\lceil #1\right\rceil}

\definecolor{colourAone}{HTML}{F0C3C3}
\definecolor{colourAtwo}{HTML}{F3DDA0}
\definecolor{colourAthree}{HTML}{B9DDD6}
\definecolor{colourBone}{HTML}{BDC3FF}
\definecolor{colourBtwo}{HTML}{D9C5E5}
\definecolor{colourBthree}{HTML}{C7DCAF}
\tikzset{
  coloured vertex/.style={circle,draw=black!75,line width=.6pt,
    minimum size=9.5mm,inner sep=1pt,align=center,font=\small},
  graph edge/.style={draw=black!65,line width=.65pt},
  recolouring arrow/.style={-{Stealth[length=2.5mm]},line width=.85pt}
}
\newcommand{\colourvertex}[5]{%
  \node[coloured vertex,fill=#5] (#1) at #2
    {\shortstack{\scriptsize $#3$\\[-1pt]$#4$}};
}

\newcommand{\Yvertexsize}{8.2mm}
\tikzset{
  square vertices/.style={
    coloured vertex/.append style={
      rectangle,
      minimum size=\Yvertexsize,
      inner sep=1pt
    }
  }
}

\usepackage{xcolor}
\definecolor{cblue}{RGB}{0,70,140}
\definecolor{cgreen}{RGB}{100,140,0}
\definecolor{cred}{RGB}{190,10,50}

\usepackage[hyphens]{url}
\usepackage[colorlinks,pagebackref]{hyperref}
\hypersetup{citecolor=cgreen,linkcolor=cblue,urlcolor=cblue}
\usepackage[capitalise,nameinlink,noabbrev,compress]{cleveref}

\renewcommand*{\backref}[1]{}
\renewcommand*{\backrefalt}[4]{%
    \ifcase #1 Not cited.%
    \or $\uparrow$#2%
    \else $\uparrow$#2%
    \fi%
}
\let\oldbibliography\bibliography
\renewcommand{\bibliography}[1]{%
  {%
    \hypersetup{linkcolor=cred}%
    \IfFileExists{bibstyle.bst}{\bibliographystyle{bibstyle}}%
                               {\bibliographystyle{abbrv}}%
    \oldbibliography{#1}%
  }%
}

\newcommand{\affiliation}{\footnote}
\makeatletter
\def\@fnsymbol#1{\ensuremath{\ifcase#1\or *\or \dagger\or \ddagger\or \mathsection\or \|\or **\or \dagger\dagger \or \ddagger\ddagger \else\@ctrerr\fi}}
\makeatother

\author{
W. Cames van Batenburg\affiliation{D\'epartement d'Informatique, Universit\'e libre de Bruxelles, Belgium (\textsf{\href{mailto:w.p.s.camesvanbatenburg@gmail.com}{w.p.s.camesvanbatenburg@gmail.com}}). Supported by the Belgian National Fund for Scientific Research (FNRS).}}

\title{The stability threshold for colouring reconfiguration}
\date{}
\hypersetup{pdftitle={The stability threshold for colouring reconfiguration}}
\date{\today}
\begin{document}
\maketitle
\begin{abstract}
The \emph{stability threshold} of a graph $G$ is the least integer $k(G)$ such that the reconfiguration graph 
of proper $k$-colourings of $G$ has the same diameter for all $k\ge k(G)$. 
For every $\Delta \ge 3$, we show that the largest stability threshold among graphs with maximum degree $\Delta$ is precisely $2\Delta-1$. This is asymptotically twice the threshold for rapid mixing of Glauber dynamics on proper $k$-colourings.
\end{abstract}

\section{Introduction}

Given a graph $G$ and a positive integer $k$, the \emph{reconfiguration graph}
$\C_k(G)$ has the proper $k$-colourings of $G$ for vertices, two of which are
adjacent if and only if they differ on precisely one vertex of $G$. We write
$n=n(G)$, $\Delta=\Delta(G)$ and $\mu=\mu(G)$ for the number of vertices,
the maximum degree and the maximum size of a matching of $G$,
respectively.

While there are graphs $G$ for which $\C_{\Delta+1}(G)$ is disconnected, it has long been known~\cite{jerrum1995very} that $R_k(G)$ is connected for all $k\ge \Delta+2$. 
How large can its diameter be in this regime? 
Cambie, Cranston and the author~\cite{CCC} showed that the diameter of $\C_k(G)$ has the same value $n+\mu$ for all $k\geq 2\Delta+1$. This raised the question whether it already holds at the \emph{connectivity threshold} $k=\Delta+2$, but this was disproved in~\cite{CvB26}: there are graphs $G$ with $\diam \C_{\Delta+2}(G) \ge n+ \tfrac{3}{2} \mu-2$. 

Motivated by this, we define the \emph{stability threshold} of a graph $G$ as the smallest integer $k(G)$ such that $R_k(G)$ has the same diameter $n+\mu$ for every $k\ge k(G)$. 
The stability threshold of a class of graphs $\mathcal{G}$ is $\sup_{G\in \mathcal{G}} k(G)$. For the class $\mathcal{G}_{\Delta}$ of graphs with maximum degree $\Delta$, we write $k_{\Delta}=k(\mathcal{G}_{\Delta})$.
The results in~\cite{CCC} imply that $k_{\Delta} \le 2\Delta+1$ for all $\Delta$, while constructions in~\cite{CvB26} give $k_{\Delta}\ge \Delta+3$ for all even $\Delta \ge 8$. It is easy to see that $k_1=3$, in~\cite{CCC} it was shown that $k_2=4$, and De Meyer~\cite{DeMeyer26} proved that $k_3=5$.
 In this note, we show that this pattern already breaks at $k_4$. We give the precise answer for all $\Delta$, as follows.

\begin{theorem}\label{thm:threshold}
For every positive integer $\Delta$,
$$
 k_\Delta=
 \max\{\Delta+2,\,2\Delta-1\}.
$$
The same holds if we restrict to the class of $\Delta$-regular graphs.
\end{theorem}

The reconfiguration graph $\C_k(G)$ is the underlying transition graph of the Glauber dynamics for sampling proper $k$-colourings of $G$. A longstanding conjecture, dating back to Jerrum~\cite{jerrum1995very}, asserts that the associated Markov chain mixes rapidly whenever $k\ge\Delta+2$. 
 Recently~\cite{BobanEtAl26} established rapid mixing for $k\ge (1+o(1))\Delta$, and Shi and Shao~\cite{ShiShao26} announced a proof of Jerrum's conjecture. 
Thus, somewhat surprisingly, the stability threshold is asymptotically twice the threshold for rapid mixing.

For the upper bound we adapt an argument of De Meyer. For the lower bound, we construct graphs based on permutations.
As it turns out, these constructions also provide improved lower bounds in terms of only $n$. In~\cite{CCC} and~\cite{CvB26}, it was conjectured that
$\diam\C_{\Delta+2}(G)\leq \lfloor \frac{3}{2} n \rfloor$. This would have been sharp due to both complete graphs and balanced complete bipartite graphs. We disprove it. In fact, for \emph{each}
$\Delta+2\leq k<k_\Delta$ there are examples for which $\diam\C_k(G)>\tfrac32 n$.

\begin{theorem}\label{thm:regular}
For all integers $\Delta\geq 4$ and all $k\in\{\Delta+2,\ldots, 2\Delta-2\}$,
there exists a $\Delta$-regular 
$n$-vertex graph $G$ 
with a perfect matching such that
\begin{align*}
\diam\C_k(G) 
 > \tfrac{3}{2} n =n+\mu.    
\end{align*}
\end{theorem}

In the proof we actually obtain infinitely many connected $\Delta$-regular $n$-vertex graphs $G$ with $\diam \C_k(G) \ge (\tfrac{3}{2}+ \frac{1}{3k\cdot k!}) n$. No effort was made to optimize the excess term $\frac{1}{3k\cdot k!}$.
On the upper bound side, we mention that $\diam\C_{k}(G)\leq 2n-1$ for every $n$-vertex graph $G$ and $k\ge \Delta+2$, as was proved in~\cite{CCC} and generalized to hypergraphs in~\cite{CvB26}.


\subsection*{Organization}

In Section~\ref{sec:lower} we show that for every graph with maximum degree $\Delta$ and for every $k\ge \max(\Delta+2,2\Delta-1)$, the diameter of $\C_k(G)$ is at least the stable diameter $n+\mu$.
In Section~\ref{sec:upper}, we show that the diameter is also at most $n+\mu$ in that regime. Together these show that the stability threshold $k_{\Delta}$ is at most $\max(\Delta+2,2\Delta-1)$. The corresponding lower bound on $k_{\Delta}$ is obtained via the construction in Section~\ref{sec:construction}, which we modify in Section~\ref{sec:regular} to obtain \emph{regular} graphs with the same properties. This proves Theorem~\ref{thm:threshold}. Because the constructions have a perfect matching, they satisfy $n+\mu=\lfloor 3n/2\rfloor$, so they also prove Theorem~\ref{thm:regular}.

\section{Lower bound on the diameter, at and above the stability threshold}\label{sec:lower}

A natural way to find two colourings at distance at least $n+\mu$ is to swap the colours on the ends of each edge of a maximum matching. For that to work, the resulting colouring needs to be proper as well. In~\cite{CCC}, such a swap graph argument was used to show that $\diam \C_{k}(G) \ge n+\mu$ for all $k\ge 2\Delta$. Here we extend it to $k=2\Delta-1$, by using Brooks' theorem.

\begin{lemma}\label{lem:lower}
If $k\geq\max\{\Delta+2,2\Delta-1\}$, then
$\diam\C_k(G)\geq n+\mu$.
\end{lemma}
\begin{proof}
We may assume that $G$ is connected.
Given a maximum matching $M$, define the \emph{swap graph} $\widehat{G}_M$ by adding to
$G$ an edge $uv$ whenever $uu',vv'\in M$ and $u'v'\in E(G)$. We will first show that $\widehat{G}_M$ is $k$-colourable for some maximum matching $M$. Initially choose $M$ arbitrarily. Note that $\Delta(\widehat{G}_M) \le 2\Delta-1$. If $\Delta \le 2$ then $k \ge \Delta+2 \ge 2\Delta-1$, which directly implies that  $\widehat{G}_M$ is $k$-colourable.

If $\Delta\geq 3$ then
by Brooks' Theorem, $\widehat{G}_M$ is $(2\Delta-1)$-colourable (and hence $k$-colourable) unless it is
isomorphic to $K_{2\Delta}$.
So suppose that
$\widehat{G}_M=K_{2\Delta}$.
Then $M$ must be perfect, $G$ is $\Delta$-regular, and between
any two edges of $M$ there are precisely two edges of $G$
sharing a common endpoint. Indeed, at least two such edges
are needed for the swap graph to be complete, and any
additional edge would violate the maximum degree bound.

Hence, there exist $xx',yy'\in M$ such that $x$ is adjacent
to both $y$ and $y'$. Since $d_G(x)=d_G(x')$, there exists
another edge $zz'\in M$ such that $x'$ is adjacent to both
$z$ and $z'$. By symmetry, we may assume that $y$ is adjacent
to both $z$ and $z'$. Now consider the perfect matching
$$ M'=(M\setminus\{xx',yy',zz'\})
        \cup\{xy',x'z,yz'\}.$$
Since $x'zyz'$ is a $4$-cycle with $x'z,yz'\in M'$,
swapping with respect to $M'$ maps the edge $zy$ to the edge $x'z'$, thus producing an edge that was already present in $G-M'$. 
Therefore $\widehat{G}_{M'}$ has a vertex of degree strictly smaller than $2\Delta-1$. Since it has precisely $2\Delta$ vertices, it is noncomplete and hence $(2\Delta-1)$-colourable.

We have shown that there exists a maximum
matching $M$ of $G$ such that $\widehat{G}_M$ admits a proper
$k$-colouring $\alpha$. Let $\beta$ be obtained from $\alpha$
by swapping the colours on the endpoints of each edge in $M$,
and greedily assigning each vertex not saturated by $M$ a colour
distinct from its colour in $\alpha$ and from the colours
of its neighbours in $\beta$. By the definition of
$\widehat{G}_M$, $\beta$ is also a proper $k$-colouring of $G$.
In any recolouring sequence from $\alpha$ to $\beta$, every
vertex must be recoloured at least once, and at least one
endpoint of each edge in $M$ must be recoloured at least
twice. Therefore $\diam(\C_k(G)) \geq \operatorname{dist}(\alpha,\beta)    \geq n+|M| = n+\mu$, as desired.
\end{proof}
\section{Upper bound on the diameter, at and above the stability threshold}\label{sec:upper}

For the reverse inequality $\diam\C_k(G)\leq n+\mu$, we prove a generalization to list colourings. Given a list-assignment $L:V(G)\rightarrow 2^{\mathbb{N}}$, an \emph{$L$-colouring} is a proper vertex-colouring $c$ such that $c(v)\in L(v)$ for every vertex $v$.  Two $L$-colourings are considered \emph{adjacent} if they differ on precisely one vertex. The conclusion of Lemma~\ref{lem:upper} below was proved for lists $L(v)$ of size $\ge 2\deg(v)+1$ in~\cite{CCC}. To obtain the same result for smaller lists, we adapt
De Meyer's proof for subcubic graphs~\cite[Section~3]{DeMeyer26}.

\begin{lemma}\label{lem:upper}
Let $G$ be an $n$-vertex graph and let $L$ be a list assignment such that
$$|L(v)|\geq\max\{\deg(v)+2,\,2\deg(v)-1\}
 \qquad\text{for every }v\in V(G).$$
Then any two $L$-colourings of $G$ are at distance at most $n+\mu$.
\end{lemma}

\begin{proof}
We proceed by induction on $n$, the statement being vacuously true for $n=0$.
Let $\alpha$ and $\beta$ be two proper $L$-colourings of $G$. Since we may
reverse any recolouring sequence, we are free to recolour vertices in
$\alpha$ as well as in $\beta$.

Suppose that, for some nonempty $S\subseteq V(G)$, we can make the two
colourings agree on $S$ in at most $|S|+\mu(G[S])$ recolourings in total.
We fix the colours on $S$, delete $S$ and remove from the list of each
remaining vertex the colours that are fixed on its neighbours in $S$. Each list
loses at most one colour per deleted neighbour, so the resulting lists
satisfy the induction hypothesis on $G-S$. By induction, we are done, as
$$|S|+\mu(G[S])+n-|S|+\mu(G-S)\leq n+\mu(G).$$

In particular, taking $S$ to consist of a single vertex, we may assume that
$\alpha(v)\neq\beta(v)$ for every vertex $v$, and that we cannot recolour
any vertex directly to its colour in the other colouring. Thus, for each
colour $c$ in the union of the lists, the graph
$$G_c=G[\alpha^{-1}(c)\cup\beta^{-1}(c)]$$
is bipartite with parts $\alpha^{-1}(c)$ and $\beta^{-1}(c)$ and has no
isolated vertices.

Suppose first that every $G_c$ is a matching. Choose a vertex $u$. It has a
unique neighbour $v$ with $\alpha(v)=\beta(u)$, and $v$ in turn has a unique
neighbour $w$ with $\alpha(w)=\beta(v)$. Possibly $w=u$. In $\alpha$,
recolour $w$ to any other available colour, which exists since
$|L(w)|\geq \deg(w)+2$. Now recolour $v$ to $\beta(v)$ and then $u$ to $\beta(u)$.
Indeed, when we recoloured $w$, its neighbour $v$ still had colour $\beta(u)$,
so that $w$ could not have received this colour. We have made the two
colourings agree on the ends of the edge $uv$ in three recolourings, as
required.

We may thus take $S$ to be the vertex set of a component of some $G_c$ on
at least three vertices. Let $W$ be a minimum vertex cover of $G[S]$
containing no degree-$1$ vertex of $G[S]$. Such a cover exists since we can replace any
degree-$1$ vertex in a minimum vertex cover by its unique neighbour, which itself does not have degree $1$. By K\"onig's Theorem, $|W|=\mu(G[S])$.

We consider the vertices of $W$ one by one. At each vertex we make the
two colourings agree on a colour different from $c$, using at most two
recolourings. In doing so we never give colour $c$ to any vertex, and we
leave all earlier agreements on $W$ intact. We continue to write
$\alpha,\beta$ for the current colourings.

Let $v$ be the next vertex of $W$. It still has colour $c$ in one of the
two colourings, since we only change an occurrence of $c$ when we deal
with the vertex itself. By symmetry we may assume that $\alpha(v)=c$, and we write $\beta(v)=b$.

If at most one neighbour of $v$ has colour $b$ in $\alpha$, recolour this
neighbour, if it exists, to any other available colour, and then recolour
$v$ to $b$ in $\alpha$. The neighbour cannot be a vertex on which we
already made the colourings agree, by properness of $\beta$. Moreover,
it cannot receive colour $c$ since it is adjacent to $v$.

Otherwise $b$ occurs at least twice among the neighbours of $v$ in colouring $\alpha$. We claim that \emph{another} colour
also occurs at least twice among the $2\deg(v)$ neighbours of $v$ (counted with multiplicity) in $\alpha$ and $\beta$. Indeed, if we have already dealt with some
neighbour $w$ of $v$ in $W$, its common colour $\alpha(w)=\beta(w)$ occurs twice and differs from $b$.
If there is no such neighbour, then at least two neighbours of $v$ still
have colour $c$ in $\beta$, since $v$ does not have degree $1$ in $G[S]$.

Consequently, at most $2\deg(v)-2$ distinct colours occur on the neighbours
of $v$. As $|L(v)|\geq 2\deg(v)-1$, there is a colour $d \in L(v)$ that does not appear on the neighbours of $v$ in either $\alpha$ or $\beta$. Thus we can recolour $v$ to the same colour $d$ in both
colourings. This colour differs from $c$. Indeed, by minimality of $W$,
$v$ has a neighbour in $S\setminus W$, and this neighbour still has colour
$c$ in $\beta$. This concludes the argument that every vertex of $W$ is recoloured to a colour distinct from $c$, using at most $2|W|$ recolourings so far.

Finally, because $W$ is a vertex-cover of $G[S]$, we have that $S\setminus W$ is an independent set. Each vertex $v$ of $S\setminus W$ still has colour $c$ in the colouring (either $\alpha$ or $\beta$) in which it originally had this colour. In the other colouring, every neighbour of $v$ originally coloured $c$ belongs to $S$, and hence to $W$. All such neighbours have lost colour $c$, and no new occurrence of $c$ was created while processing $W$. We may therefore recolour each vertex of $S\setminus W$ to $c$ in the other colouring, in any order.
In total we used at most
$2|W|+|S\setminus W|=|S|+\mu(G[S])$ recolourings.
\end{proof}

\section{Lower bound on the diameter, below the stability threshold}\label{sec:construction}

In this section we will construct, for every fixed $\Delta\ge 4$ and $k \in \{\Delta+2,\Delta+3,\ldots, 2\Delta-2\}$, a graph $G$ with maximum degree $\Delta$ such that $\C_k(G)$  has diameter strictly larger than $\tfrac32 n(G)$. 

From now on we describe two colourings $\alpha$ and $\beta$ of a graph by giving
each vertex $v$ the label $a\to b$, where
$a=\alpha(v)$ and $b=\beta(v)$ are distinct. We call an edge with ends
labelled $a\to b$ and $b\to a$ a \emph{swap edge}. For a fixed recolouring sequence
from $\alpha$ to $\beta$, we call a vertex \emph{single} if it is recoloured
precisely once.

Our strategy is to construct a graph $G$ and two special $k$-colourings $\alpha$ and $\beta$, such that $(G,\alpha,\beta)$ has a perfect matching consisting of swap edges. The main building blocks of $G$ will be $k!$ disjoint \emph{blocks}, which we will define shortly. For a contradiction, we will assume that the distance between $\alpha$ and $\beta$ is at most $\tfrac{3}{2}n$. The perfect matching of swap edges implies that every vertex of $G$ is either single or recoloured precisely twice. Moreover, using a very specific perfect matching of swap edges, we will deduce that there exists some block for which all but one vertex is single. By the structure of blocks (see Claim~\ref{cl:block} below), this will then imply that the remaining vertex in that block has to be recoloured at least three times, a contradiction. We now give the details.

\subsection*{Auxiliary claims and the definition of blocks}

\begin{claim}\label{cl:alternation}
Suppose a graph $G$ has a perfect matching of swap edges, admitting a recolouring sequence of
length $\tfrac32 n$. Then on each edge of this matching one endpoint is
single and the other is recoloured twice. Moreover, if $C$ is an even cycle
of swap edges and $G-V(C)$ has a perfect matching of swap edges, then
the single vertices on $C$ alternate with those recoloured twice.
\end{claim}

\begin{claimproof}
Each edge of the perfect matching requires at least three recolourings
of its ends, so equality holds on every edge. For the second assertion,
extend the matching of $G-V(C)$ in each of the two ways along $C$. Every
edge of $C$ belongs to one of the two resulting perfect matchings.
\end{claimproof}

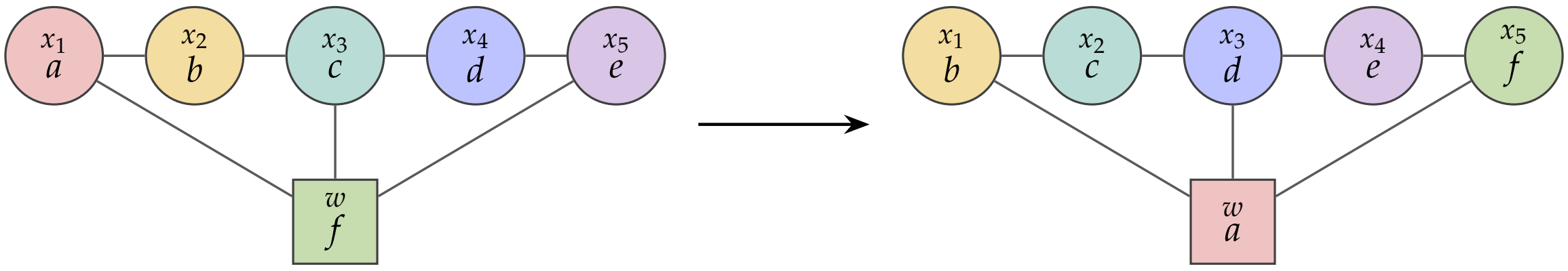
\begin{figure}[htbp]
\centering
\begin{tikzpicture}
\begin{scope}
  \colourvertex{ax1}{(0,0)}{x_1}{a}{colourAone}
  \colourvertex{ax2}{(1.37,0)}{x_2}{b}{colourAtwo}
  \colourvertex{ax3}{(2.74,0)}{x_3}{c}{colourAthree}
  \colourvertex{ax4}{(4.11,0)}{x_4}{d}{colourBone}
  \colourvertex{ax5}{(5.48,0)}{x_5}{e}{colourBtwo}
  \begin{scope}[square vertices]
    \colourvertex{aw}{(2.74,-1.62)}{w}{f}{colourBthree}
  \end{scope}
  \draw[graph edge] (ax1)--(ax2)--(ax3)--(ax4)--(ax5)
                    (ax1)--(aw)--(ax5) (ax3)--(aw);
\end{scope}
\begin{scope}[xshift=8.75cm]
  \colourvertex{bx1}{(0,0)}{x_1}{b}{colourAtwo}
  \colourvertex{bx2}{(1.37,0)}{x_2}{c}{colourAthree}
  \colourvertex{bx3}{(2.74,0)}{x_3}{d}{colourBone}
  \colourvertex{bx4}{(4.11,0)}{x_4}{e}{colourBtwo}
  \colourvertex{bx5}{(5.48,0)}{x_5}{f}{colourBthree}
  \begin{scope}[square vertices]
    \colourvertex{bw}{(2.74,-1.62)}{w}{a}{colourAone}
  \end{scope}
  \draw[graph edge] (bx1)--(bx2)--(bx3)--(bx4)--(bx5)
                    (bx1)--(bw)--(bx5) (bx3)--(bw);
\end{scope}
\draw[recolouring arrow] (6.28,-.67)--(7.95,-.67);
\end{tikzpicture}
\caption{A block with the colourings $\alpha$ (left) and $\beta$ (right).
The neighbours $x_1,x_3,x_5$ of $w$ account for the pairs of colours
$\{a,b\},\{c,d\},\{e,f\}$, respectively, so that every colour appears in the neighbourhood of $w$.}
\label{fig:block}
\end{figure}

Let $p_1,\ldots,p_k$ be a permutation of the colours. Give the vertices
of a path $x_1\ldots x_{k-1}$ the labels $p_i\to p_{i+1}$, and give one
further vertex $w=x_{k}$ the label $p_k\to p_1$. Join $w$ to both ends of the
path and to some of its internal vertices, in such a way that
$$ \bigcup_{i\,:\,x_i\in N(w)}\{p_i,p_{i+1}\}=\{p_1,\ldots,p_k\}.$$
This ensures that each of the $k$ colours appears in the neighbourhood of $w$ in at least one of the two colourings. We call the resulting graph a \emph{block}. See Figure~\ref{fig:block}
for an example.

\begin{claim}\label{cl:block}
If $x_1,\ldots,x_{k-1}$ are all single, then $w$ is recoloured at least
three times.
\end{claim}

\begin{claimproof}
Since $x_i$ wants the colour of $x_{i+1}$, the unique recolourings of the
path vertices occur in the order $x_{k-1},\ldots,x_1$. Before $x_{k-1}$
can receive colour $p_k$, the vertex $w$ has to give up this colour.
On the other hand, $w$ can only receive colour $p_1$ after $x_1$ has
been recoloured. If $w$ is recoloured only twice, it therefore has the
same intermediate colour throughout the recolourings of all the path
vertices. This colour differs from both $p_i$ and $p_{i+1}$ for every
neighbour $x_i$ of $w$, which leaves us no colour at all.
\end{claimproof}

\FloatBarrier

\subsection*{The construction}

Fix $\Delta\geq 4$ and $\Delta+2\leq k\leq 2\Delta-2$, and write
$[k]=\{1,\ldots,k\}$. We first give a construction with maximum degree
$\Delta$. In Section~\ref{sec:regular} we will make it $\Delta$-regular.

For each of the $k!$ permutations of $[k]$ take a block as above. Make $w$
adjacent to all the odd-indexed vertices of the path and to $x_{k-1}$.
These $\ceil{k/2}$ neighbours already
account for all $k$ colours, since all $k$ colours appear in $\alpha(N(w))\cup \beta(N(w))$. Since
$\ceil{k/2}\leq\Delta-1\leq k-1$, we can add edges from $w$ to further
vertices of the path until $\deg(w)=\Delta-1$. We choose the same set of
indices in every block.

For each vertex $x_i$ of each block, say with label $a\to b$, add a path
$x_i y_i z_i$, where the new vertex $y_i$ has label $b\to a$ and the new vertex $z_i$ has label $a\to b$. Note that the resulting \emph{augmented block} has $3k$ vertices.
Finally, we connect all augmented blocks by adding edges in the following way. For each unordered pair $\{a,b\}$ of colours, put all the $z$-vertices 
labelled $a\to b$ or $b\to a$ on a single even cycle $C_{a,b}$, alternating between the two labels. This alternation is possible because the number of $z$-vertices labelled $a\to b$ equals the number of $z$-vertices labelled $b\to a$.


Denote the resulting graph by $G_{\Delta,k}$. Both colourings are proper,
since the labels on the ends of each edge differ in both entries.
Each $w$ has degree $\Delta$, each path vertex $x_i\neq w$ has degree at most
four, and $\deg(y_i)=2$ and $\deg(z_i)=3$ for all $i$. Each of the $k!$ augmented blocks has $3k$ vertices, so $n(G_{\Delta,k})=3k\cdot k!$.

\begin{lemma}\label{lem:permutations}
The graph $G_{\Delta,k}$ has a perfect matching and
$\dist_{\C_k(G_{\Delta,k})}(\alpha,\beta)\geq\tfrac32 n(G_{\Delta,k})+1$.
\end{lemma}

\begin{proof}
The edges $x_iy_i$ together with alternate edges on each of the cycles
of $z$-vertices form a perfect matching of swap edges. Suppose for a contradiction that there
is a recolouring sequence of length $\tfrac32 n(G_{\Delta,k})$ between $\alpha$ and $\beta$.

By Claim~\ref{cl:alternation}, for each unordered pair $\{a,b\}$, either
all $z$-vertices labelled $a\to b$ are single, or all those labelled
$b\to a$ are single, and precisely one of these alternatives holds.
This yields a tournament on $[k]$, in which we orient $a$ towards $b$
if the $z$-vertices labelled $a\to b$ are single.

What does this tell us about the vertices of the blocks? If $z_i$ is
single, then $y_i$ has to be recoloured at least twice, as $y_iz_i$ is
a swap edge. Since $x_iy_i$ belongs to our perfect matching, $x_i$ is single.
Thus \emph{every} vertex of a block whose label is an arc of the tournament
is single.

Recall that every tournament has a directed Hamilton path. 
Let $p_1,\ldots,p_k$ be the vertices in order on such a path and consider
the block corresponding to this permutation. All of $x_1,\ldots,x_{k-1}$
are single. By Claim~\ref{cl:block}, $w$ is recoloured at least three times. This contradicts Claim~\ref{cl:alternation}.
\end{proof}

\section{Proofs of the main theorems}\label{sec:regular}
\begin{proof}[Proof of Theorem~2]
We adapt the construction of $G_{\Delta,k}$ from Section~\ref{sec:construction} to form a $\Delta$-regular graph. Every augmented block meets a cycle of
$z$-vertices, and any two such cycles $C_{a,b}, C_{c,d}$ meet a common augmented block since their colour pairs $\{a,b\}$ and $\{c,d\}$ can both occur consecutively in one permutation. Thus $G_{\Delta,k}$ is connected.

Choose an integer  $m \ge \Delta-2$ and take $2m$ disjoint copies $A_1,B_1,A_2,B_2\ldots, A_m,B_m$ of $G_{\Delta,k}$. Use the colourings $\alpha$ and $\beta$ on each $A_i$,  and  use the colourings $\beta$ and $\alpha$ on each $B_i$. In other words: for each vertex $v$ of $G_{\Delta,k}$, if its copy in $A_i$ has label $a\to b$, then its copy in $B_i$ has the reversed label $b\to a$.
For every vertex $v$ with  $r(v):=\Delta-\deg(v)>0$, make the copy of $v$ in $A_i$ adjacent to its copies in $B_i, B_{i+1}, \ldots, B_{i+r(v)-1}$. 
Since $\deg(v)\ge 2$, we have $r(v)\le m$, so these neighbours are distinct. Note that the subgraph induced by the copies of $v$ is an $r(v)$-regular graph, which is connected if $r(v)\ge 2$. As each $v$ gained $r(v)$ neighbours, the resulting graph $G$ is $\Delta$-regular. Since $G_{\Delta,k}$ contains a vertex $y_i$ of degree $2$, we have $r(y_i) \ge 2$, so $G$ is connected.

Moreover, both colourings remain
proper since every new edge is a swap edge. 

The original perfect matchings in the copies of $G_{\Delta,k}$ together form a perfect matching of $G$.
Every recolouring sequence between the two colourings restricts on each
copy to a sequence from $\alpha$ to $\beta$ or vice versa. Summing
over the copies and applying Lemma~5 gives
$$\diam R_k(G) \ge 2m\bigl(\tfrac32 n(G_{\Delta,k})+1\bigr) 
=\left(\tfrac{3}{2} + \frac{1}{n(G_{\Delta,k})} \right) n(G) = \left(\tfrac{3}{2} + \frac{1}{3k\cdot k!} \right) n(G).
$$
Because we have the freedom to choose any $m\ge \Delta-2$, there exist infinitely many such graphs.

\end{proof}

\begin{proof}[Proof of Theorem~\ref{thm:threshold}]
From Lemmas~\ref{lem:lower} and~\ref{lem:upper} with list $L(v)=\{1,\ldots,k\}$ for every vertex $v$, we obtain that $\diam\C_k(G)=n+\mu$
for every $k\geq\max\{\Delta+2,2\Delta-1\}$, and hence $k_{\Delta} \le \max\{\Delta+2,2\Delta-1\}$. It remains to prove $k_{\Delta} \ge \max\{\Delta+2,2\Delta-1\}$. 
For $\Delta\geq 4$, take $k=2\Delta-2$ in
Theorem~\ref{thm:regular}. For $\Delta\leq 3$, every $(\Delta+1)$-colouring
of $K_{\Delta+1}$ is isolated in its reconfiguration graph, so the diameter
is infinite. In all cases a connected $\Delta$-regular graph witnesses
the lower bound.
\end{proof}

\textbf{Remark.}
At $k=2\Delta-2$, the graph $G_{\Delta,k}$ is $2$-degenerate and triangle-free. Consequently, for all $\Delta\ge 4$, the stability threshold for the class of $2$-degenerate triangle-free graphs with maximum degree $\Delta$ is also equal to $k_{\Delta}=2\Delta-1$.

\section{Open problems}
We precisely determined the stability threshold $k_{\Delta}$ for the class of graphs with maximum degree $\Delta$. However, determining the stability threshold $k(G)$ for any single graph $G$ remains an interesting problem. The upper bound 
$k(G)\le k_{\Delta(G)}$ is still valid, but not sharp for every $G$.

What about other graph classes, such as classes defined via forbidden minors or forbidden (induced) subgraphs? Star graphs $K_{1,k}$ with $k\ge 2$ have stability threshold $k+1$, 
so the stability threshold of a subgraph-closed class is finite if and only if its maximum degree is bounded. 
Therefore for many (but certainly not all) natural classes, we still need to add a condition that the maximum degree is bounded, in order to obtain a sensible answer.
As an example of such a result: De Meyer~\cite{DeMeyer26} proved that the class of complete multipartite graphs with maximum degree $\Delta$ has stability threshold $\Delta+2$, for every $\Delta \ge 1$.
What about the class of planar graphs with maximum degree $\Delta$? We also refer to the list of open problems at the end of~\cite{CvB26}. 

\subsection*{Declaration of AI use}
Yes. 
\subsection*{Declaration of AI use, expanded}
An AI model discovered the crucial permutation-based lower bound construction for $k\le 2\Delta-2$. The model was also used to assist with writing the proof. The human shortened, simplified, clarified and otherwise rewrote it, favouring elegant arguments over obtaining the best possible constants. For example, the initial construction was based on only a specific strict subset of the permutations of $k$, which allowed the graphs to be a little smaller but clouded the idea behind the construction. An AI-assisted Lean formalization is available at~\cite{Cam26Lean}.
\bibliography{stability}

\end{document}